\documentclass[12pt,reqno]{amsart}

\usepackage{amsfonts}
\usepackage{amsmath}
\usepackage{amssymb}
\usepackage{amsthm}
\usepackage{xcolor}
\usepackage{graphicx}
\usepackage{tikz}
\usepackage{pgfplots}
\pgfplotsset{compat=1.18}
\allowdisplaybreaks
\usepackage{hyperref}
\usepackage{wasysym}
\usepackage{listings}

\hypersetup{
	colorlinks=true,       
	linkcolor=blue,        
	citecolor=blue,        
	urlcolor=cyan          
}

\pgfmathdeclarefunction{den}{1}{%
	\pgfmathparse{(4 + 2*sqrt(2)) - (2*sqrt(2) + 2)*cos(#1)}%
}
\pgfmathdeclarefunction{expx}{1}{%
	\pgfmathparse{exp(cos(#1))}%
}
\newtheorem{main}{}[section]

\newtheorem{theorem}[main]{Theorem}
\newtheorem{lemma}[main]{Lemma}

\numberwithin{equation}{section} 

\makeatletter
\let\c@equation\c@main 
\makeatother

\begin{document}
	\title{Convexity radii for starlike functions of order 1/2}
	
	\author[A. Lakshmipriya and V. Ravichandran]{ Lakshmipriya Arul \and Vaithiyanathan Ravichandran}
	
	\address{Department of Mathematics,
		National Institute of Technology,
		Tiruchirappalli-620015, India}
	
	\email{arullakshmipriya24@gmail.com; ravic@nitt.edu, 		vravi68@gmail.com}

	\begin{abstract}
			In this paper, we investigate various convexity properties of the class of starlike functions of order \(1/2\). We determine the sharp radius for uniform convexity and several other domain-specific convexity radii. The proofs are based on the application of Dieudonn\'e's lemma, following a proof technique derived from an earlier work of MacGregor. By estimating the associated analytic quantities and establishing suitable inclusion relations between their image regions and the corresponding convexity domains, we obtain the desired radii. The sharpness of the results is verified using appropriate extremal functions. These results provide a unified approach for determining various convexity radii for functions in the class.	
	\end{abstract}
	
	
	
	\maketitle
	
	\section{Introduction}
	
Let \(\mathbb{D}\) denote the open unit disk  $\mathbb{D}=\{z\in\mathbb{C}:|z|<1\}$ and  \(\mathcal{A}\) denote the class of analytic functions
\(f:\mathbb{D}\to\mathbb{C}\) normalized by  $f(0)=0$ and $ f'(0)=1$.
The subclass of \(\mathcal{A}\) consisting of univalent functions is denoted by \(\mathcal{S}\).
A domain \(\Omega\) is said to be \emph{starlike with respect to a point}
\(a\in\Omega\) if, for every \(z\in\Omega\), the line segment joining \(a\)
and \(z\) lies entirely in \(\Omega\). Accordingly, a function \(f\in\mathcal{A}\) is
called \emph{starlike} if \(f(\mathbb{D})\) is starlike with respect to the
origin. The class of all starlike functions, which forms a subclass of \(\mathcal{S}\)  is denoted by \(\mathcal{ST}\). An analytic characterization of a starlikeness is given by \cite[p.~125, Problem~109]{MR1492447}
\begin{equation*}
	\operatorname{Re}\left(\frac{zf'(z)}{f(z)}\right)>0.
\end{equation*}
More generally, \(\operatorname{Re}\left(zf'(z)/f(z)\right)>\alpha\)  defines the class of starlike functions of order \(\alpha\) denoted by \(\mathcal{ST(\alpha)}.\) In this paper we primarily consider the starlike function of order \(1/2,\) denoted by \(\mathcal{ST}(1/2).\)  A function \(f\in \mathcal{A}\) is said to be \emph{convex of order} $\alpha$ if
\[
\operatorname{Re}\left(1+\frac{zf''(z)}{f'(z)}\right)>\alpha.
\]
The subclass of \(\mathcal{S}\) of all convex functions of order $\alpha$ is denoted by $\mathcal{CV(\alpha).}$  For the special case \(\alpha=0\), we write \(\mathcal{CV}\) for the class of convex functions. A classical result of Alexander states that a normalized analytic function $f(z)$ is convex if and only if the function $z f'(z)$ is starlike.  A function  \(f\in \mathcal{A}\) is said to be uniformly convex \cite{MR1145573} if every circular arc in \(\mathbb{D}\), whose centre also lies in \(\mathbb{D}\), is mapped by \(f\) onto a convex arc.  An equivalent analytic definition is , a function \(f\in \mathcal{A}\) is said to be \emph{uniformly convex} if \(1+ zf''(z)/f'(z) \) belongs to the parabolic region \(\Omega=\{w\in\mathbb{C}:\operatorname{Re}w>\lvert w-1\rvert\}.\)  We denote \(\mathcal{B}_0,\) the class of schwarz functions, which consists of functions \(w:\mathbb{D}\to\mathbb{D}\) satisfying \(w(0)=0,\) ultimately the function satisfying the hypothesis of the Schwarz's lemma.  For any two analytic functions \(f,g:\mathbb{D}\rightarrow\mathbb{C},\) we say that \(f\) is \emph{subordinate} to \(g,\) written as \(f \prec g,\) if there exist a function \(w\in \mathcal{B}_0\) such that \(f(z)=g(w(z)).\) We also consider the class \(\Phi\) introduced by Ma and Minda  \cite{MR1343506} consisting of analytic functions \(\varphi\) satisfying \(\operatorname{Re}(\varphi)>0, \quad z\in \mathbb{D}\), such that \(\varphi(\mathbb{D})\) is symmetric with respect to the real axis and starlike with respect to \(\varphi(0)=1\) with \(\varphi'(0)>0.\)  For \(\varphi\in \Phi,\) the Ma-Minda classes  \(\mathcal{ST}(\varphi)\) and \( \mathcal{CV}(\varphi)\) consist of functions \(f\in \mathcal{A}\) such that \(zf'(z)/f (z)\prec \varphi\) and \(1+ zf''(z)/f'(z)  \prec \varphi\) respectively.
	
The \emph{radius of convexity} for the class \(\mathcal{ST}(\alpha)\) is defined as the largest \(r\in (0,1]\) such that every function \(f\in\mathcal{ST}(\alpha)\) is convex in the disk \(|z|<r.\)  Equivalently,
\[
\mathcal{R_{CV}}(\mathcal{ST}(\alpha)) =\sup\left\{r\in(0,1]:\operatorname{Re}\left(1+\frac{zf''(z)}{f'(z)}\right)>0\text{ for all }|z|<r,\ f\in\mathcal{ST}(\alpha)\right\}.
\]
In 1963,  MacGregor \cite{MR150282} proved that the radius of convexity for the class of starlike functions of order 1/2 is  \( \mathcal{R_{CV}}(\mathcal{ST}(1/2))=\sqrt{2\sqrt{3}-3}.\) In the same year  Robertson \cite{MR151596} proved the same for meromorphic functions.
	
The \emph{\(\mathcal{CV}(\varphi)\) radius} for the class \(\mathcal{ST}(\alpha)\) is defined as
\[
\mathcal{R_{CV_{\varphi}}}(\mathcal{ST}(\alpha))=\sup\left\{r\in(0,1]:1+\frac{zf''(z)}{f'(z)} \in \varphi(\mathbb{D})\text{ for all }|z|<r,\ f\in\mathcal{ST}(\alpha)\right\}.
\]
Motivated by the result of MacGregor on the radius of convexity of \(\mathcal{ST}(1/2)\), we investigate several convexity properties associated with this class and its Ma--Minda generalizations. In particular, we determine the radius of uniform convexity for \(\mathcal{ST}(1/2)\) and obtain convexity radii corresponding to several important geometric regions, including the lemniscate and lune domains. The proofs are based on Dieudonn\'e's lemma and suitable estimates for the associated analytic functions, together with sharpness arguments that identify the corresponding extremal functions.

\section{Main results}

We begin this section by recalling the classical argument of MacGregor \cite{MR150282} for determining the radius of convexity of \(\mathcal{ST}(1/2)\). This provides the underlying framework for the subsequent results, where analogous techniques are employed to determine various convexity radii associated with Ma--Minda classes and their corresponding image domains and several other regions.  We first recall the proof of MacGregor's result: The Radius of convexity of the class of starlike functions of order 1/2 is  \(\mathcal{R_{CV}}(\mathcal{ST}(1/2))=\sqrt{2\sqrt{3}-3}\approx 0.68125.\)  This estimate is sharp. To establish this result, let \(f\in\mathcal{ST}(1/2)\) and define \(p(z)=zf'(z)/f(z).\)  Then \(p(0)=1\) and \( \operatorname{Re}p(z)>1/2,\quad z\in\mathbb{D}.\)  Consequently, \(p\) is subordinate to the function \(1/(1-z)\). Hence, by the definition of subordination, there exists a Schwarz function \(w\in\mathcal{B}_0\) such that
\[
p(z)=\frac{1}{1-w(z)},\qquad z\in\mathbb{D}.
\]
Since \(f(z)p(z)=zf'(z)\), taking the logarithmic derivative gives
\[
\frac{zf'(z)}{f(z)}+\frac{zp'(z)}{p(z)} = 1+\frac{zf''(z)}{f'(z)}.
\]
Substituting the expressions for \(p\) and \(p'\) in terms of \(w\) and simplifying, we obtain
\begin{equation}\label{p2dieudonne}
		1+\frac{zf''(z)}{f'(z)} = \frac{1+zw'(z)}{1-w(z)}=\frac{1+w(z)}{1-w(z)}+\frac{zw'(z)-w(z)}{1-w(z)}.
\end{equation}
Now, let \(|z|=r<1\) and  \(|w(z)|=\rho.\)  Since \(w\in\mathcal{B}_0\), Schwarz's lemma yields \(|w(z)|\leq |z|=r,\) and hence \(0\leq \rho\leq r.\)
The following form of Dieudonn\'e's lemma \cite{ali2026introduction} will be useful in our analysis.
\begin{lemma}[Dieudonn\'e's Lemma]
	Let \(w\in\mathcal{B}_0\) and suppose that \(w(z_0)=w_0\), where
	\(z_0\neq 0\). Then the region of values of \(w'(z_0)\) is contained in the
	closed disk \(\overline{\mathbb{D}}(c_1,r_1)\), where
	\[
	c_1=\frac{w_0}{z_0},
	\qquad
	r_1=
	\frac{|z_0|^2-|w_0|^2}
	{|z_0|(1-|z_0|^2)}.
	\]
\end{lemma}
\noindent Applying Dieudonn\'e's lemma to \eqref{p2dieudonne}, we obtain
\begin{equation}\label{p2realconvex}
	\operatorname{Re}\left(1+\frac{zf''(z)}{f'(z)}\right)
	\geq
	\frac{1-|w|^2}{|1-w|^2}
	-
	\frac{r^2-\rho^2}
	{(1-r^2)|1-w|},
\end{equation}
where \(w=w(z).\) Let \(x=|1-w| \) and \( \delta=(r^2-\rho^2)/(1-r^2) ,\) we have \(1-\rho\leq x\leq 1+\rho.\) Consequently, \eqref{p2realconvex} can be written as
\begin{equation*}
	\operatorname{Re}\left(1+\frac{zf''(z)}{f'(z)}\right) \ge \frac{1-\rho^2}{x^2}-\frac{\delta}{x} =:A(x).
\end{equation*}
Differentiating \(A(x)\) with respect to \(x\), we obtain
\[
A'(x)=\frac{\delta x-2(1-\rho^2)}{x^3}.
\]
Since \(x>0, \) the sign of \(A'(x)\) is determined by the numerator \(B(x):=\delta x-2(1-\rho^2).\) Differentiating \(B(x)\) with respect to \(x,\) we have \(B'(x)=\delta>0.\)  Therefore, \(B(x)\) is increasing in \([1-\rho,1+\rho]\) and hence maximum of \(B(x)\) is attained at \(x=1+\rho.\)
\[
B(1+\rho)=\displaystyle\frac{r^2-\rho^2}{1-r^2}(1+\rho)-2(1-\rho^2).
\]
Since \(1-r^2>0\) and \(1+\rho>0,\) the numerator of \(B(1+\rho)\) after simplifying and dividing by \(1+\rho\) becomes \( 3r^2-2-2\rho(r^2-1)-\rho^2.\)  Now, consider the function
\[
F(\rho):= \rho^2 +2\rho(r^2-1)+2-3r^2, \qquad \rho\in [0,r].
\]
Since $F(\rho)$ is a parabola open upward, its minimum on the interval is attained either at an endpoint or at its vertex.  Thus, \(\min\{ F(\rho)\}\in \{F(0), F(r), F(1-r^2)\}.\) We now evaluate these three quantities. \(F(0)=2-3r^2>0 \) whenever \(r<\sqrt{2/3}\approx 0.816.\) Since \(\mathcal{R_{CV}}=0.681<\sqrt{2/3},\) we have \(F(0)>0\) in  \([0,\mathcal{R_{CV}}].\) Next at the other end point \(F(r)=2(1-r^2) (1-r)>0\) for every \(r\in [0,\mathcal{R_{CV}}].\) Finally, at the vertex, we have \(F(1-r^2)=1-r^2-r^4>0\) for \(r \in \left(0,\sqrt{ (\sqrt{5}-1)/2}\right).\) Since \(\mathcal{R_{CV}}< \sqrt{ (\sqrt{5}-1)/2}, \)    we have \(F(1-r^2)>0\) for  \(r \in [0,\mathcal{R_{CV}}].\)  Therefore, \(\min\{ F(\rho)\}>0, \quad \rho\in [0,r]\) where \(r\in [0,\mathcal{R_{CV}}].\) As a result we have \(B(1+\rho)<0\) and consequently, \(A'(x)<0\) for \(r \in [0,\mathcal{R_{CV}}]\).
Therefore, \(A(x)\) is decreasing and the minimum value of \(A(x)\) is attained at \(x=1+\rho,\) giving
\[
A(1+\rho)=\frac{(1-\rho)(1-r^2)-r^2+\rho^2}{(1+\rho)(1-r^2)}.
\]
Consider the numerator as a function in \(\rho,\)  defined as
\[
H(\rho):= \rho^2-\rho(1-r^2)+(1-2r^2).
\]
It represents a parabola open upward having vertex at \( \rho=(1-r^2)/2. \)  The minimum on the interval is attained either at an endpoint or at its vertex.  Thus,  \[\min \{H(\rho)\}=\min \{H(0), H(r),H((1-r^2)/2)\}.\]  At the first end point \(\rho=0,\) we have \(H(0)=1-2r^2>0\) whenever \(r<\sqrt{1/2}\approx0.707.\)  Since, \(\mathcal{R_{CV}}<0.707,\) we obtain \(H(0)>0\) for  \(r \in [0,\mathcal{R_{CV}}].\)  Moreover, \(H(r)= (1-r^2)(1-r)>0 \) whenever \(r \in [0,\mathcal{R_{CV}}].\) At the vertex \(H\left( (1-r^2)/2\right)= (3-6r^2-r^4)/4 >0\) for \(r<\sqrt{2\sqrt{3}-3}\approx 0.68125. \)  Thus the radius of convexity for \(\mathcal{ST}(1/2)\) is given by \(\mathcal{R_{CV}}(\mathcal{ST}(1/2))=\sqrt{2\sqrt{3}-3}.\)  To establish the sharpness of this radius, consider the extremal Schwarz function
\[
w(z)=z\frac{a-z}{1-az}, 
\]
Then from \eqref{p2dieudonne}, we have
\[
1+\frac{zf''(z)}{f'(z)}=\frac{1-a z+(a^2-2)z^2+a z^3}{(1-a z)(1-2a z+z^2)}.
\]
For \(\mathcal{R_{CV}}=\sqrt{2\sqrt3-3}\) and for the choice of \(a= \mathcal{R_{CV}}/\sqrt3\, \text{ and } z=\mathcal{R_{CV}},\) we have
\[
1+\frac{\mathcal{R_{CV}}f''(\mathcal{R_{CV}})}{f'(\mathcal{R_{CV}})}=0.
\]	
Therefore, \(|z|=\mathcal{R_{CV}},\) the defining inequality of convexity becomes equality.  As a result, the radius \(\mathcal{R_{CV}}=\sqrt{2\sqrt3-3}\) cannot be improved, and hence the estimate is sharp.

The technique developed in the preceding discussion will be employed in our subsequent analysis.   Goodman \cite{MR1145573} introduced the class of uniformly convex functions following his work on uniform starlike functions \cite{MR1097287}.  A function \(f(z)\) is said to be \emph{uniformly convex} in \(\mathbb{D}\) if \(f(z)\in \mathcal{CV}\) and for every circular arc \( \gamma \) contained in \(\mathbb{D}\), whose center \(\zeta\) also in \(\mathbb{D}\), the image \(f(\gamma)\) is a convex arc. We denote by \(\mathcal{UCV}\) the subclass of \(\mathcal{S}\) of all such functions. Analytically,  a function \(f \in \mathcal{A}\) is uniformly convex if and only if the convexity expression \( (1+ zf''(z)/f'(z)) \)  lies in the parabolic region \(\{z \in \mathbb{C}:\operatorname{Re}\left(z\right)>\left| z -1\right|\}\)  \cite{MR1128729}.  The \emph{radius of uniform convexity} of a class \(\mathcal{M}\) is defined by
\[
\mathcal{R}_{\mathcal{UCV}}(\mathcal{M})=\sup\left\{r\in(0,1]:\operatorname{Re}\left(1+\frac{zf''(z)}{f'(z)}\right)>\left| \frac{zf''(z)}{f'(z)} \right|\text{ for all }|z|<r,\ f\in\mathcal{M}\right\}.
\]
\begin{theorem}
	The raduis of uniform convexity for the class of starlike functions of order \(1/2\) is \[\mathcal{R}_{\mathcal{UCV}}(\mathcal{ST}(1/2))=1/3.\]
\end{theorem}
\begin{proof}
Let \(f \in \mathcal{ST}(1/2)\), and let \(\lvert z \rvert=r<1.\) Since \(w(z)=w\in \mathcal{B}_0,\) Schwarz's lemma gives \(\lvert w \rvert \le \lvert z \rvert =r.\) Thus, we have \(\lvert w\rvert =\rho \le r.\)
Define
\[
W(z)=1+\frac{zf''(z)}{f'(z)}.
\]
Our objective is to determine the largest \(r\) such that \(W(z)\) belongs to the region \(\Omega=\{ z \in \mathbb{C}: \operatorname{Re}\left(z\right)>\left| z -1\right| \}\) for \(\lvert z \rvert <r.\) From \eqref{p2dieudonne}, we have
\[
W-1=\frac{2w}{1-w}+\frac{zw'-w}{1-w}.
\]
Applying Dieudonne's lemma, we obtain
\begin{equation} \label{p2ucveqn2}
	\lvert W-1 \rvert \le  \frac{2\rho}{|1-w|} + \frac{r^2 -\rho^2}{(1-r^2)\lvert 1-w \rvert}.
\end{equation}
Combining \eqref{p2realconvex} and \eqref{p2ucveqn2}, we have
\begin{equation*}
	\operatorname{Re}\left(W\right) - \lvert W-1 \rvert  \ge \frac{1-\rho^2}{\lvert 1-w \rvert^2} -  \frac{2\rho}{|1-w|} -\frac{2(r^2 -\rho^2)}{(1-r^2)\lvert 1-w \rvert}.
\end{equation*}
Since \(|1-w|\ge 0, \) multiplying by \(|1-w|\) on both side and applying the triangular inequality \(1-\rho \le \lvert 1-w \rvert \le 1+\rho\) produces
\begin{align*}
	(\operatorname{Re}\left(W\right) - \lvert W-1 \rvert )|1-w| &\ge \frac{1-\rho^2}{(1+\rho)} - 2\rho -\frac{2(r^2 -\rho^2)}{(1-r^2)}.
\end{align*}
Simplifying the expression on the right-hand side gives
\begin{equation}\label{p2uniformlyconvex}
(\operatorname{Re}\left(W\right) - \lvert W-1 \rvert )|1-w|   \ge \frac{(1-3\rho)(1-r^2)-2(r^2 -\rho^2)}{(1-r^2)}.
\end{equation}
Since \( 1-r^2>0\) the sign of the right-hand side of \eqref{p2uniformlyconvex} is determined by the numerator.  Accordingly, define the numerator as a function of \(\rho\), given by
\begin{align*}
	H(\rho)&= 2\rho^2 -3\rho(1-r^2)+1-3r^2, & \rho\in [0,\mathcal{R}_{\mathcal{UCV}}].
\end{align*}
The function \(H(\rho)\) is a parabola open upward, with its vertex at \(\rho=3(1-r^2)/4\).  Hence, the minimum of \(H(\rho)\) is attained either at one of the endpoints or at the vertex. Therefore, \(\min \{H(\rho)\}=\min \{H(0), H(\mathcal{R}_{\mathcal{UCV}}),  H(3(1-r^2)/4)\}.\) At the first end point,  \(H(0)=1-3r^2>0\) if \(r<\sqrt{1/3}\approx 0.5775.\)  Since \(\mathcal{R}_{\mathcal{UCV}}=1/3\approx 0.3333 < \sqrt{1/3}, \text{ we have } H(0)>0, \text{ for }\rho \in [0,\mathcal{R}_{\mathcal{UCV}}].\)
Next, we examine whether the vertex lies within the interval \([0,\mathcal{R}_{\mathcal{UCV}}].\) The vertex \(3(1-r^2)/4 \text{ belongs to } [0,\mathcal{R}_{\mathcal{UCV}}]\) if and only if \(3(1-r^2)/4 \le   \mathcal{R}_{\mathcal{UCV}}. \) Since \(r<1/3, \) we have \(1-r^2 \ge 8/9 \) which further implies \(3(1-r^2)/4 \ge 2/3 >1/3=\mathcal{R}_{\mathcal{UCV}}.\)  Therefore, the vertex lies outside the interval \([0,\mathcal{R}_{\mathcal{UCV}}]\) and consequently \(\min \{H(\rho)\}\ne   H(3(1-r^2)/4).\)  Finally, at the other end point, \(H(r)=(1-3r)(1-r^2)>0\) if and only if \(r<1/3=\mathcal{R}_{\mathcal{UCV}}. \)  Hence, from equation \eqref{p2uniformlyconvex}, \(f\) is uniformly convex for  \(|z|<1/3.\) Thus \(\mathcal{R}_{\mathcal{UCV}}(\mathcal{ST}(1/2))=1/3 \) is the radius of uniform convexity. 
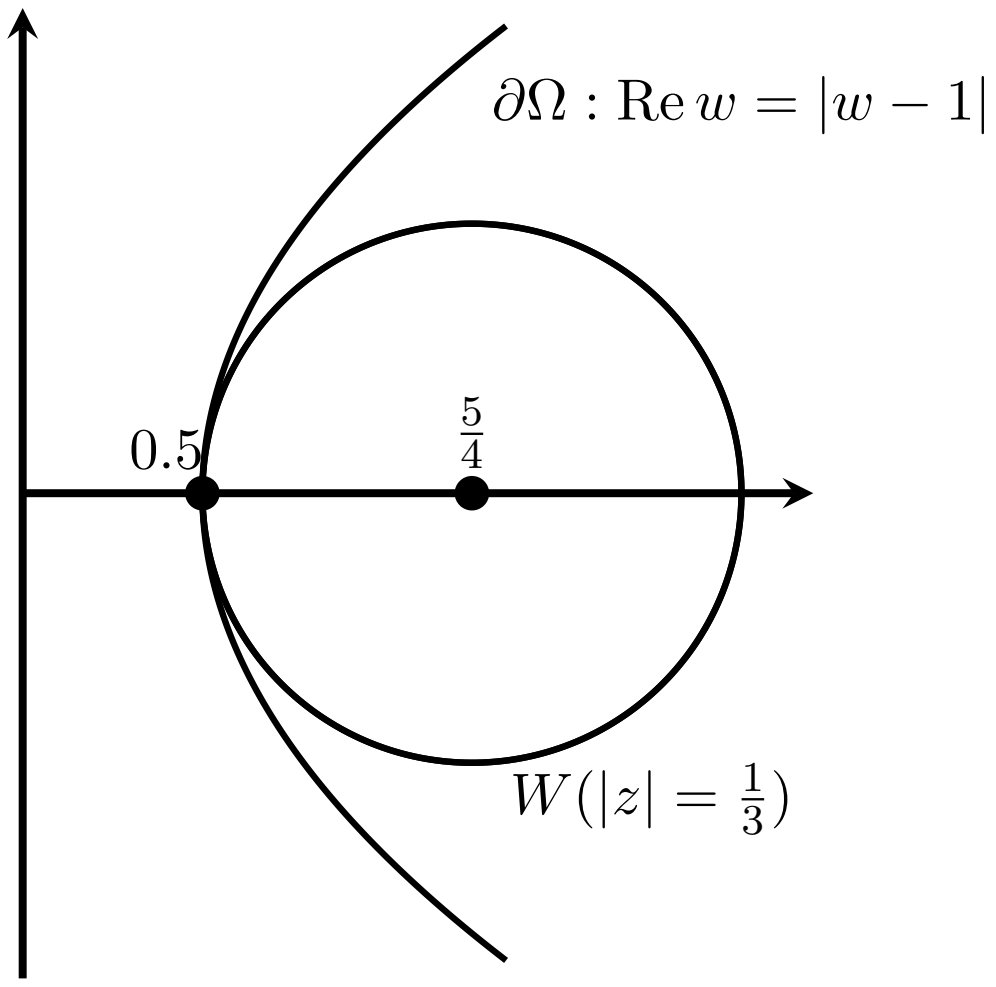
\begin{figure}[h]
	\centering
	\begin{tikzpicture}
		\begin{axis}[
			axis lines=middle,
			xlabel={ },
			ylabel={ },
			xmin=0, xmax=2.2,
			ymin=-1.35, ymax=1.35,
			xtick={0},
			ytick={0},
			axis equal image,
			width=11cm,
			height=8cm,
			clip=false,
			line width=1.5pt,
			every axis plot/.append style={line width=1.5pt}
			]
			
			\addplot[
			domain=-1.3:1.3,
			samples=200,
			very thick
			]
			({(x^2+1)/2},{x});
			
			\addplot[
			domain=0:360,
			samples=300,
			very thick
			]
			({5/4 + (3/4)*cos(x)},
			{      (3/4)*sin(x)});
			
			\addplot[
			domain=0:360,
			samples=300,
			draw=none
			]
			({5/4 + (3/4)*cos(x)},
			{      (3/4)*sin(x)});
			
			\addplot[
			domain=0:360,
			samples=300,
			very thick
			]
			({5/4 + (3/4)*cos(x)},
			{      (3/4)*sin(x)});
			
			\addplot[
			only marks,
			mark=*,
			mark size=2.5pt
			]
			coordinates {(0.5,0)};
			
			\node[
			anchor=south west,
			font=\small
			] at (axis cs:0.8,0)
			{ };
			
			\addplot[
			only marks,
			mark=*,
			mark size=2.5pt
			]
			coordinates {(1.25,0)};
			
			\node[
			anchor=south,
			font=\small
			] at (axis cs:1.25,0)
			{$\frac54$};
			
			\node[
			anchor=south,
			font=\small
			] at (axis cs:0.4,0)
			{$0.5$};
%
%
			\node[
			font=\small,
			align=center
			] at (axis cs:2,1.08)
			{$\partial\Omega: \operatorname{Re}w=|w-1| $};
			
			\node[
			font=\small,
			align=center
			] at (axis cs:1.75,-0.85)
			{$W(\lvert z\rvert=\frac13)$};
			
			
		\end{axis}
	\end{tikzpicture}
	\caption{The region  $\Omega=\{w\in \mathbb{C}: \operatorname{Re}(w)>|w-1|\}$ and the extremal disk under $W(z)=(1+z)/(1-z)$ for the sharp radius $\mathcal{R}_{\mathcal{UCV}}=1/3$.}
	\label{fig:sharpness_ucv}
\end{figure}
To establish the sharpness of the radius, consider the extremal function of the class \(\mathcal{ST}(1/2),\) namely the Koebe function of order 1/2, given by \(f(z)=z/(1-z).\) For this function,
\[
W(z)=\frac{1+z}{1-z}.
\]
For \(|z|=\mathcal{R}_{\mathcal{UCV}}=1/3,\) choosing   \(z=-1/3,\) we obtain
\[
\operatorname{Re}\left(W\left(-\frac{1 }{3}\right) \right)=\left| W\left(-\frac{1 }{3}\right) -1 \right| =\frac{1}{2}.
\]
Thus the defining inequality for uniform convexity becomes an equality at \(z=-1/3.\) Consequently, the radius \(\mathcal{R}_{\mathcal{UCV}}=1/3\) cannot be improved and hence the estimate is sharp.
\end{proof}
	
In 1996, Sok\'o{\l} and Stankiewicz \cite{MR1473947} introduced the lemniscate starlike class \(\mathcal{ST}_L,\) consisting of normalized univalent function \(f \in \mathcal{A}\) for which the image of the unit disk under the transformation \(zf'(z)/f(z)\) is contained in the region \(\Omega_{L}:=\{w\in\mathbb{C}:|w^2-1|<1\}\).  They also determined the radius of convexity for the class \(\mathcal{ST}_L\).  We determine the radius of lemniscate convexity for the class   \(\mathcal{ST}(1/2).\)  The \(\mathcal{CV}_L\)-\emph{radius} of a class \(\mathcal{M},\) is defined by
\[
\mathcal{R}_{\mathcal{CV}_L}(\mathcal{M})=\sup\left\{r\in(0,1]:\left|\left(1+\frac{zf''(z)}{f'(z)}\right)^2-1\right|<1
\text{ for all }|z|<r, f\in\mathcal{M}\right\}.
\]
	
\begin{theorem}
The \({\mathcal{CV}_L}\)-radius for the class of starlike functions of order \(1/2\) is \[ \mathcal{R}_{\mathcal{CV}_L}(\mathcal{ST}(1/2))=3-2\sqrt{2}.\]
\end{theorem}
\begin{proof}
Let \(f \in \mathcal{ST}(1/2)\), and let \(\lvert z \rvert=r<1.\) Since, \(w(z)=w\in \mathcal{B}_0,\) Schwarz's lemma gives \(\lvert w \rvert \le \lvert z \rvert=r.\) Thus, we have \(\lvert w\rvert =\rho \le r.\) Define
\[
W(z)=1+\frac{zf''(z)}{f'(z)}.
\]
Our objective is to find the largest \(r\) such that \(W(z)\) belongs to the region \(\Omega_L=\{ w \in \mathbb{C}: |w^2-1|<1 \}\) for all \(\lvert z \rvert <r.\)   From \eqref{p2ucveqn2}, we have
\[
\lvert W-1 \rvert \le   \frac{2\rho+\delta}{\lvert 1-w \rvert}  ,
\]
where \(\delta=(r^2-\rho^2)/(1-r^2).\) On the other hand, since \(W+1= (2+zw'-w)/(1-w),\) we have
\[
\lvert W+1 \rvert \le \frac{2}{\left| 1-w \right|} + \frac{r^2 -\rho^2}{(1-r^2)\lvert 1-w \rvert}=\frac{2 +\delta}{\lvert 1-w \rvert}.
\]
Since \(|w|=\rho, \text{ the triangular inequality gives } 1-\rho\le |1-w| \le 1+\rho. \) Consequently,
\begin{equation*}
	\lvert W-1 \rvert  \le  \frac{2\rho+\delta}{ 1-\rho }, \qquad
	\lvert W+1 \rvert \le \frac{2 +\delta}{ 1-\rho }.
\end{equation*}
Therefore, the product becomes
\begin{align*}
	|W^2-1| &\le \left(\frac{2\rho+\delta}{1-\rho}\right)\left(\frac{2+\delta}{1-\rho}\right)=\frac{\left(r^2-\rho^2+2\rho(1-r^2)\right)\left(r^2-\rho^2+2(1-r^2)\right)}{(1-\rho)^2(1-r^2)^2}.
\end{align*}	
Define a function
\[
\varphi(r,\rho)=\frac{\left(r^2-\rho^2+2\rho(1-r^2)\right)\left(r^2-\rho^2+2(1-r^2)\right)}{(1-\rho)^2(1-r^2)^2}, \qquad 0<r<1, \quad 0\le \rho \le r.
\]
Differentiating \(\varphi(r,\rho)\) with respect to \(\rho\) partially, we obtain		
\begin{equation} \label{p2lempar}
	\frac{\partial \varphi}{\partial \rho}=\frac{2\left(2\rho-\rho^2+r^2-2\right)\left(\rho^2+r^2\rho-\rho-1\right)}{(1-\rho)^3(r^2-1)^2}.
\end{equation}
Since \((1-\rho)^3(r^2-1)^2>0,\) the sign of \(\partial\varphi/\partial\rho\) is determined by the numerator.  Observe that  \(\left(2\rho-\rho^2+r^2-2\right)=-\left((\rho-1)^2+(1-r^2)\right)<0.\)  Now, define 
\[
G(\rho):=\left(\rho^2+r^2\rho-\rho-1\right)=\rho^2-\rho(1-r^2)-1, \quad \rho \in [0,r]. 
\] 
The function \(G(\rho)\) is a parabola open upward, with vertex at \((1-r^2)/2.\)  Hence, its minimum on \([0,r]\) is attained either at one of the endpoints or at the vertex, therefore \(\min \{G(\rho)\}=\min \{G(0), G(r),  G((1-r^2)/2)\}.\)  At the first end point, \(G(0)=-1<0.\) At the other end point, \(G(r)=r^2+r^3-1-r=(1+r)(r^2-1)<0 \text{ for } r\in (0,1).\)  At the vertex, \(G((1-r^2)/2)=-(1-r^2)^2/4-1<0.  \)  Therefore, \(G(\rho)<0, \text{ for }\rho \in[0,r].\) It follows from \eqref{p2lempar} that \(\partial\varphi/\partial\rho>0, \text{ for } \rho\in[0,r].\)  Thus, \(\varphi(r,\rho)\) is increasing with respect to \(\rho,\) and consequently its maximum is attained at \(\rho=r,\)  then \(\max_\rho\{\varphi(r,\rho)\}=\varphi(r,r).\)
Evaluating at \(\rho=r,\) we obtain
\[
\varphi(r,r)=\frac{4r}{(1-r)^2}.
\]
Therefore, \(\varphi(r,r)<1\) if and only if \(4r/(1-r)^2<1\) which is equivalent to  \(r<3-2\sqrt{2}.\)  Thus, the largest \(r\) such that \(W \in \Omega\) for all \(\lvert z \rvert<r\) is \(3-2\sqrt{2}=\mathcal{R}_{\mathcal{CV}_L}(\mathcal{ST}(1/2)). \)
\begin{figure}[ht]
	\centering
	\begin{tikzpicture}
		\begin{axis}[
			axis lines=middle,
			xlabel={ },
			ylabel={ },
			xmin=-0.15, xmax=1.75,
			ymin=-0.75, ymax=0.75,
			xtick={0},
			ytick={0},
			axis equal image,
			width=11cm,
			height=8cm,
			xlabel style={
				at={(axis description cs:0.98,0.43)},
				anchor=west
			},
			ylabel style={
				at={(axis description cs:0.47,0.98)},
				anchor=south
			},
			clip=false,
			line width=1.5pt,
			every axis plot/.append style={line width=1.5pt}
			]
			
			%
			
			\addplot[
			domain=-pi:pi,
			samples=300,
			very thick
			]
			(
			{sqrt(2*cos(deg(x)/2))*cos(deg(x)/4)},
			{sqrt(2*cos(deg(x)/2))*sin(deg(x)/4)}
			);
			
			
			%
			
%
			\addplot[
			domain=0:360,
			samples=300,
			very thick
			]
			(
			{3*sqrt(2)/4 + sqrt(2)/4*cos(x)},
			{sqrt(2)/4*sin(x)}
			);
			
			
			\addplot[
			only marks,
			mark=*,
			mark size=2.5pt
			]
			coordinates {(1.06066017,0)};
			
			\node[
			anchor=south,
			font=\tiny
			] at (axis cs:1.06066017,0)
			{$\displaystyle 3/2\sqrt2$};
			
			
			\addplot[
			only marks,
			mark=*,
			mark size=2.5pt
			]
			coordinates {(1.41421356,0)};
			
			\node[
			above right,
			font=\tiny
			] at (axis cs:1.41421356,0)
			{$\sqrt{2}$};
%
			
%
%
			
			\node[
			font=\small,
			align=center
			] at (axis cs:0.85,0.60)
			{$\displaystyle
				\partial\Omega_L:\ |W^2-1|=1$};
			\node[
			font=\small,
			align=center
			] at (axis cs:1.0,-0.15)
			{$\displaystyle
				W(|z|=3-2\sqrt2)$};
			
%
%
%
		\end{axis}
	\end{tikzpicture}
	
	\caption{The region  $\Omega_L=\{W\in\mathbb C:|W^2-1|<1\}$ and the extremal disk under $W(z)=(1+z)/(1-z)$ for the sharp radius $\mathcal{R}_{\mathcal{CV}_L} =3-2\sqrt{2}$.}
	\label{fig:sharpness_CVL}
\end{figure}
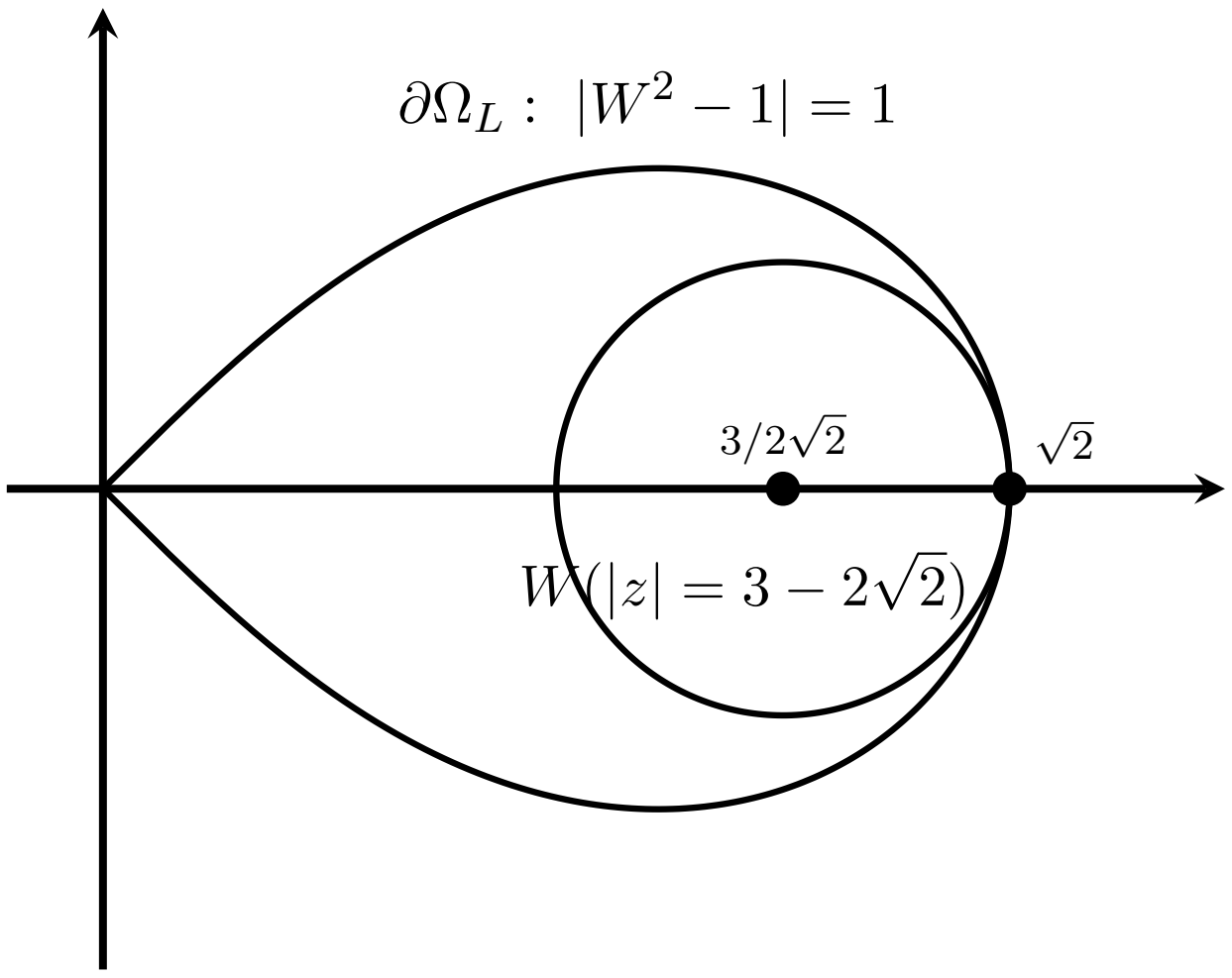
To establish sharpness of this radius, consider the function \(f(z)=z/(1-z) \in \mathcal{ST}(1/2).\)  For this function,  \(W(z)=(1+z)/(1-z).\) For the choice \(z=\mathcal{R}_{\mathcal{CV}_L} =3-2\sqrt{2},\) we have
\[
\lvert W^2-1\rvert = \left|\left(\frac{1+z}{1-z}\right)^2-1\right|=\left|\left(\frac{1+3-2\sqrt2}{1-3+2\sqrt{2}}\right)^2-1\right|= \left|\sqrt{2}^2-1\right|=1.
\]
Hence, the defining inequality for the lemniscate region becomes an equality at \(|z|=\mathcal{R}_{\mathcal{CV}_L}.\)
Consequently, for any \(r\le \mathcal{R}_{\mathcal{CV}_L} ,\) the class \(\mathcal{ST}(1/2)\) satisfies the required lemniscate condition in  \(|z|<r,\) whereas for any \(r>\mathcal{R}_{\mathcal{CV}_L} ,\) this condition fails.  Therefore, \( \mathcal{R}_{\mathcal{CV}_L}(\mathcal{S}^*(1/2))=3-2\sqrt{2}\) is sharp.
\end{proof}
	
In 2015, Mendiratta et al. \cite{MR3394060} established several properties of the classes \(\mathcal{ST}(e^z)\) and $\mathcal{CV}(e^z).$  In this case, \(\varphi=e^z,\) and the image of the unit disk under \(\varphi\) is given by \(\varphi(\mathbb{D})=\{w \in \mathbb{C}: |\operatorname{log}(w)|<1 \}.\) We determine the radius of exponential convexity for the class \(\mathcal{ST}(1/2).\)  The \(\mathcal{CV}_e\)-\emph{radius} of a class \(\mathcal{M}\) is defined by
\[
\mathcal{R}_{\mathcal{CV}_e}(\mathcal{M} )=\sup\left\{r\in(0,1]:\left|\operatorname{log}\left(1+\frac{zf''(z)}{f'(z)}\right)\right|<1 \text{ for all }|z|<r,\ f\in\mathcal{M}\right\}.
\]
The following lemma will be useful in determining the \({\mathcal{CV}_e}\) radius.
\begin{lemma}[Lemma 2.2 \cite{MR3394060}]\label{p2radlemexp}
Let \(1/e < C < e, \) and define
\[
\nu=\begin{cases}
	C-e^{-1}, & e^{-1}<C\le (e+e^{-1})/2;\\
    e-C, & (e+e^{-1})/2\le C <e.
	\end{cases}
\]
Then the disk \(\mathbb{D}(C,\nu)=\{w:|w-C|<\nu \}\) is contained in the region \(\Omega_e=\{w : |\operatorname{log}w|<1\}.\)
\end{lemma}
\begin{theorem}
The \({\mathcal{CV}_e}\)-radius of the class of starlike functions of order \(1/2\) is \[\mathcal{R}_{\mathcal{CV}_e}(\mathcal{ST}(1/2))=\tanh(1/2).\]
\end{theorem}
\begin{proof}
Let \(f \in \mathcal{ST}(1/2)\), and \(\lvert z \rvert=r<1.\)  Since \(w\in\mathcal{B}_0\), Schwarz's lemma gives
\(|w|\leq |z|=r.\) Thus,  we have \(|w|=\rho\leq r.\) Define
\begin{equation*}
	W(z)=1+\frac{zf''(z)}{f'(z)}.
\end{equation*}
We seek the largest \(r\) such that \(W(z)\) belongs to the region \(\Omega_e=\{ z \in \mathbb{C}: |\operatorname{log}(z)|<1 \}\) for all \(\lvert z \rvert <r.\)  We know that by Dieudonne's lemma,
\[
\left| \frac{zw'-w}{1-w} \right| \le   \frac{r^2-\rho^2}{(1-r^2)|1-w|}.
\]
Using this inequality together with \eqref{p2dieudonne}, we have the following inequality
\[
	\left| W(z)-\frac{1+\rho^2}{1-\rho^2} \right|\le \left| \frac{1+w}{1-w}- \frac{1+\rho^2}{1-\rho^2}  \right| +   \frac{ r^2-\rho^2}{(1-r^2)|1-w|}.
\]
However, the transformation \((1+w)/(1-w)\) maps the disk \(|w| \le \rho\) onto the disk \[
\mathbb{D}\left(\frac{1+\rho^2}{1-\rho^2}, \frac{2\rho}{1-\rho^2}\right).
\]
Using this disk and the triangular inequality \(1-\rho\le |1-w| \le 1+\rho,\) we obtain
\[
	\left| W(z)-\frac{1+\rho^2}{1-\rho^2} \right| \le \frac{2\rho}{1-\rho^2}+\frac{ r^2-\rho^2}{(1-r^2)(1-\rho)}.
\]
Consequently, \(W\) lies in the disk with centre \(C(\rho)=(1+\rho^2)/(1-\rho^2)\) and radius \(R(\rho)=(2\rho)/(1-\rho^2)+( r^2-\rho^2)/(1-r^2)(1-\rho).\)
Differentiating \(R(\rho)\) with respect to \(\rho\), we obtain
\[
R'(\rho)=\frac{-\rho^2-2\rho+r^2-2}{(\rho+1)^2(r^2-1)}=\frac{1}{1-r^2}+\frac{1}{(1+\rho)^2}>0, \quad \rho \in [0,r].
\]
Therefore, \(R(\rho)\) is increasing on \([0,r]\), and hence \(\max_\rho R(\rho)=R(r)=2r/(1-r^2).\)  
The corresponding centre is \(C(r)=(1+r^2)/(1-r^2).\)  Applying Lemma~\ref{p2radlemexp}, we require  \(R(r) \le C(r)-1/e\) whenever \(C(r) \le (e+e^{-1})/2,\) or \(R(r) \le e - C(r) \) whenever \(  (e+e^{-1})/2 \le C(r).\)
A direct calculation shows that \(C(r) \le (e+e^{-1})/2\) is equivalent to \(r \le (e-1)/(e+1) = \tanh(1/2).\)  In this case,
\begin{equation*}
 	 R(r)=\frac{2r}{1-r^2}  \le C(r)-\frac1e= \left(\frac{1+r^2}{1-r^2}\right)-\frac1e .
\end{equation*}
Rearranging this inequalilty gives \( r   \le (e-1)/(e+1)=\tanh\left(1/2\right).\)
For the second case, \((e+e^{-1})/2 \le C(r)  \) is equivalent to \(r \ge (e-1)/(e+1) = \tanh(1/2).\) On the other hand, the condition \(R(r) \le e-C(r)\) produces \(r \le (e-1)/(e+1). \) Therefore, \(r=(e-1)/(e+1)=\tanh(1/2).\)  Hence,  \(\mathcal{R}_{\mathcal{CV}_e}(\mathcal{ST}(1/2))=\tanh1/2.\)
\begin{figure}[ht]
	\centering
	
	\begin{tikzpicture}
		\begin{axis}[
			width=10cm,
			height=8cm,
			axis lines=middle,
			axis line style={->},
			xlabel={ },
			ylabel={ },
			xlabel style={anchor=north},
			ylabel style={anchor=east},
			xmin=-0.05, xmax=3.0,
			ymin=-1.35, ymax=1.35,
			xtick={1.54308},
			ytick={0},
			grid=none,
			axis equal image,
			clip=false,
			samples=300,
			smooth,
			clip=false,
			line width=1.5pt,
			every axis plot/.append style={line width=1.5pt}
			]
			
			%
			
			\addplot[
			domain=0:360,
			samples=250,
			smooth,
			color=black,
			line width=1.5pt
			]
			({exp(cos(x))*cos(deg(sin(x)))}, {exp(cos(x))*sin(deg(sin(x)))});
			
			%
			%
			%
			
			\addplot[
			black,
			very thick,
			domain=0:360
			]
			(
			{cosh(1) + sinh(1)*cos(x)},
			{sinh(1)*sin(x)}
			);
			
			%
			
			\addplot[
			only marks,
			mark=*,
			mark size=2.5pt
			]
			coordinates {(0.3678794412,0)};
			
			
			\addplot[
			only marks,
			mark=*,
			mark size=2.5pt
			]
			coordinates {(1.543080635,0)};
			
			\addplot[
			only marks,
			mark=*,
			mark size=2.5pt
			]
			coordinates {(2.71828,0)};
			
			\node[
			black,
			font=\small,
			anchor=south west
			]
			at (axis cs:2.15,0.95)
			{$\partial\Omega_e:|\log w|=1$};
			
			\node[
			black,
			font=\small,
			anchor=south west
			]
			at (axis cs:1.35,-0.85)
			{$W(|z|=\mathcal{R}_{\mathcal{CV}_e})$};
			
			\node[
			font=\small,
			anchor=north
			]
			at (axis cs:0.2,-0.05)
			{$e^{-1}$};
			
			\node[
			font=\small,
			anchor=north
			]
			at (axis cs:2.8,-0.05)
			{$e$};
%

%
		\end{axis}
	\end{tikzpicture}
	
	\caption{The region  $\Omega_e=\{w\in\mathbb C:|\log w|<1\}$ and the extremal disk under $W(z)=(1+z)/(1-z)$ for the sharp radius $\mathcal{R}_{\mathcal{CV}_e}=\tanh1/2$.}
	\label{fig:log-extremal}
\end{figure}
To establish the sharpness, consider the function \(f(z)=z/(1-z)\) which belongs to \(\mathcal{ST}(1/2)\).  For this function, \(W(z)=(1+z)/(1-z).\) Taking \(r=(e-1)/(e+1),\) we have \(W(r)=(1+r)/(1-r)=e.\)  Consequently, \(|\operatorname{log}W|=|\operatorname{log} e|=1.\) Thus, at \(r=(e-1)/(e+1),\) the defining inequality for the region \(\Omega_e\) becomes an equality.  Hence, the radius \(\mathcal{R}_{\mathcal{CV}_e}(\mathcal{ST}(1/2))=\tanh1/2\) cannot be improved, proving the estimate is sharp.
\end{proof}
	
In 2015, Raina and Sok\'o{\l} \cite{MR3419845} introduced the classes \(\mathcal{ST}_{\!\!\!\rightmoon} \text{ and } \mathcal{CV}_{\!\!\!\rightmoon}\) of lune starlike and lune convex functions, respectively.  These classes consists of normalized analytic function which are starlike and convex, respectively, with respect to the domain \(\Omega_{\!\!\rightmoon}=\{w:|w^2-1|<2|w|\}.\)  We determine the lune convexity for the class \(\mathcal{ST}(1/2).\)  The \(\mathcal{CV}_{\!\!\!\rightmoon}\)-\emph{radius} for a class \(\mathcal{M}\) is defined by
\[
\mathcal{R}_{\mathcal{CV}_{\!\!\!\rightmoon}}(\mathcal{M})=\sup\left\{r\in(0,1]:\left|\left(1+\frac{zf''(z)}{f'(z)}\right)^2-1\right|<2\left|1+\frac{zf''(z)}{f'(z)}\right|\text{ for all }|z|<r,\ f\in\mathcal{M}\right\}.
\]
\begin{theorem}
	The $\mathcal{CV}_{\!\!\!\rightmoon}$-radius of the class of starlike functions of order \(1/2\)  is given by \[\mathcal{R}_{\mathcal{CV}_{\!\!\!\rightmoon}}(\mathcal{ST}(1/2))=\sqrt{2}-1.\]
\end{theorem}
\begin{proof}
Let \(f \in \mathcal{ST}(1/2)\) and let \(\lvert z \rvert=r<1.\) Since \(w(z)=w\in \mathcal{B}_0,\) Schwarz's lemma gives \(\lvert w(z) \rvert \le \lvert z \rvert.\) Thus, we have \(\lvert w\rvert =\rho \le r.\) Define
\[
W(z)=1+\frac{zf''(z)}{f'(z)}.
\]
Our aim is to determine the largest \(r\) such that \(W(z)\) lies in the region \(\Omega_{\!\!\rightmoon}=\{ z \in \mathbb{C}: |w^2-1|<2|w| \}\) for all \(\lvert z \rvert <r.\)
Since from \eqref{p2dieudonne},   \(W-1=(2w+zw'-w)/(1-w) \text{ and } W+1= (2+zw'-w)/(1-w),\) we have
\begin{equation}
		\label{p2Wminusplus}
		W^2-1
		=
		\frac{(2w+zw'-w)(2+zw'-w)}{(1-w)^2}.
\end{equation}
The defining condition \(|W^2-1|<2|W|,\) is equivalently expressed as  \(|W^2-1|^2-4|W|^2<0.\)  From \eqref{p2Wminusplus} we obtain,
\[
|W^2-1|^2-4|W|^2=\frac{|2w+\eta|^2|2+\eta|^2}{|1-w|^4}-\frac{4|1+w+\eta|^2}{|1-w|^2}.\]
where \(\eta=zw'-w.\) Define \(A=|\eta|^2+4\operatorname{Re}(\eta)+4\operatorname{Re}(w)+2-2|w|^2 \text{ and } B=|\eta|^2+4\operatorname{Re}(\eta\overline{w})+2|w|^2+4\operatorname{Re}(w)-2.\) Then
\begin{equation}
		\label{eq:factorBeginning}
		|W^2-1|^2-4|W|^2
		=
		\frac{AB}{|1-w|^4}.
\end{equation}
We now estimate \(A\) and \(B\) separately.
	
For the estimate of \(A\), since \(|\eta|\leq (r^2-\rho^2)/(1-r^2)=\delta,\) we have \(|2+\eta|\geq 2-|\eta|\geq 2-\delta.\) Therefore, \(|\eta|^2+4\operatorname{Re}(\eta)=|2+\eta|^2-4\geq(2-\delta)^2-4.\)  Moreover, \(\operatorname{Re}(w)\geq-|w|=-\rho.\) Therefore, \(A\geq(2-\delta)^2-4-4\rho+2-2\rho^2.\) Substituting the value of \(\delta,\) we have
\begin{align*}
	A&\geq\left(2-\frac{r^2-\rho^2}{1-r^2}\right)^2-2(1+\rho)^2\\
	A&\ge \frac{2-8 r^2+7 r^4 +(8 r^2  -4 r^4-4) \rho+(2  -2 r^2  -2 r^4 )\rho^2+\rho^4}{(1-r^2)^2}:=F(\rho).
\end{align*}
Differentiating with respect to \(\rho,\) we obtain
\begin{equation*}
		\frac{\partial F}{\partial\rho} = \frac{4 (-1+2 r^2-r^4+\rho-r^2 \rho-r^4 \rho+\rho^3)}{(1-r^2)^2}.
\end{equation*}
On calculating, we can find that the ciritcal point determined by \(\partial F/\partial \rho=0\) lies in \([0,r]\) only when \(r>0.5436890126920764.\) Since \(\mathcal{R}_{\mathcal{CV}_{\!\!\!\rightmoon}} =\sqrt{2}-1< 0.5436890126920764,\) there is no critical point for \(F\) in \([0,\mathcal{R}_{\mathcal{CV}_{\!\!\!\rightmoon}}].\)  Hence the minimum of \(F\) on this interval must be attained only at one of the end points.  At \(\rho=0, \text{ we have } F(0)=(7r^4-8r^2+2)/(1-r^2)^2>0\) if \(r< 0.607781262065662.\) Since \(\sqrt{2}-1< 0.607781262065662,\) we have \(F(0)>0 \text{ for } 0\leq r\leq
\mathcal{R}_{\mathcal{CV}_{\!\!\!\rightmoon}}.\) At the other end point, \(F(r)= -2 (1-r^2)^2 (-1 + 2 r + r^2)>0\) for \(r<\sqrt{2}-1=\mathcal{R}_{\mathcal{CV}_{\!\!\!\rightmoon}}(\mathcal{ST}(1/2)). \) Therefore, we conclude that \(A>0 \text{ for } \rho\in[0,r], \text{ where } r<\mathcal{R}_{\mathcal{CV}_{\!\!\!\rightmoon}}.\)

We not estimate \(B\). Since \(|\eta|\leq\delta\), we have \(|\eta|^2\leq\delta^2.\) Furthermore, \(\operatorname{Re}(\eta\overline{w}) \leq |\eta||w|\leq\delta\rho,\) and \(\operatorname{Re}(w)\leq\rho.\)  Hence,
\begin{align*}
	B&\leq\left(\frac{r^2-\rho^2}{1-r^2}\right)^2+4\left(\frac{r^2-\rho^2}{1-r^2}\right)\rho+2\rho^2+4\rho-2\\
	B&\le\frac{-2+4 r^2-r^4+4( 1-  r^2 )\rho+(2  -6 r^2  +2 r^4 )\rho^2-4(1 - r^2 )\rho^3+\rho^4}{(1-r^2)^2}:=G(\rho).
\end{align*}
Differentiating with respect to \(\rho,\) we obtain
\[
	\frac{\partial G}{\partial\rho} = \frac{4 (1-r^2+\rho-3 r^2 \rho+r^4 \rho-3 \rho^2+3 r^2 \rho^2+\rho^3)}{(1-r^2)^2}.
\]
A direct calculation shows that the critical point of \(G\) lies in \([0,r]\) only when \(r> (\sqrt{5}-1)/2.\) Since \(\mathcal{R}_{\mathcal{CV}_{\!\!\!\rightmoon}}=\sqrt{2}-1<\sqrt{5}-1)/2,\) there are no critical points of \(G\) in \([0,\mathcal{R}_{\mathcal{CV}_{\!\!\!\rightmoon}}].\)  Thus the maximum of \(G(\rho)\) on this interval is attained at one of the end points. At \(\rho=0, \text{ we have } G(0)=(-2+4 r^2-r^4)/(1-r^2)^2<0\).  For  \(0<r\leq\sqrt{2}-1,\)  we have \(G(0)<0.\) At the other end point, \(G(r)=2 (-1+2 r+r^2)<0\) if \(r< \sqrt{2}-1=\mathcal{R}_{\mathcal{CV}_{\!\!\!\rightmoon}}.\)  Therefore, we conclude that \(B<0 \) in \(\rho\in [0,r] \text{ where } r<\mathcal{R}_{\mathcal{CV}_{\!\!\!\rightmoon}}.\)  Since \(A>0\) and \(B<0\), equation \eqref{eq:factorBeginning} yields
\[
		|W^2-1|^2-4|W|^2<0 , \qquad  |z|<\mathcal{R}_{\mathcal{CV}_{\!\!\!\rightmoon}}.
\]
Equivalently, we have
\[
		|W^2-1| <2|W| , \quad |z|<\mathcal{R}_{\mathcal{CV}_{\!\!\!\rightmoon}}.
\]
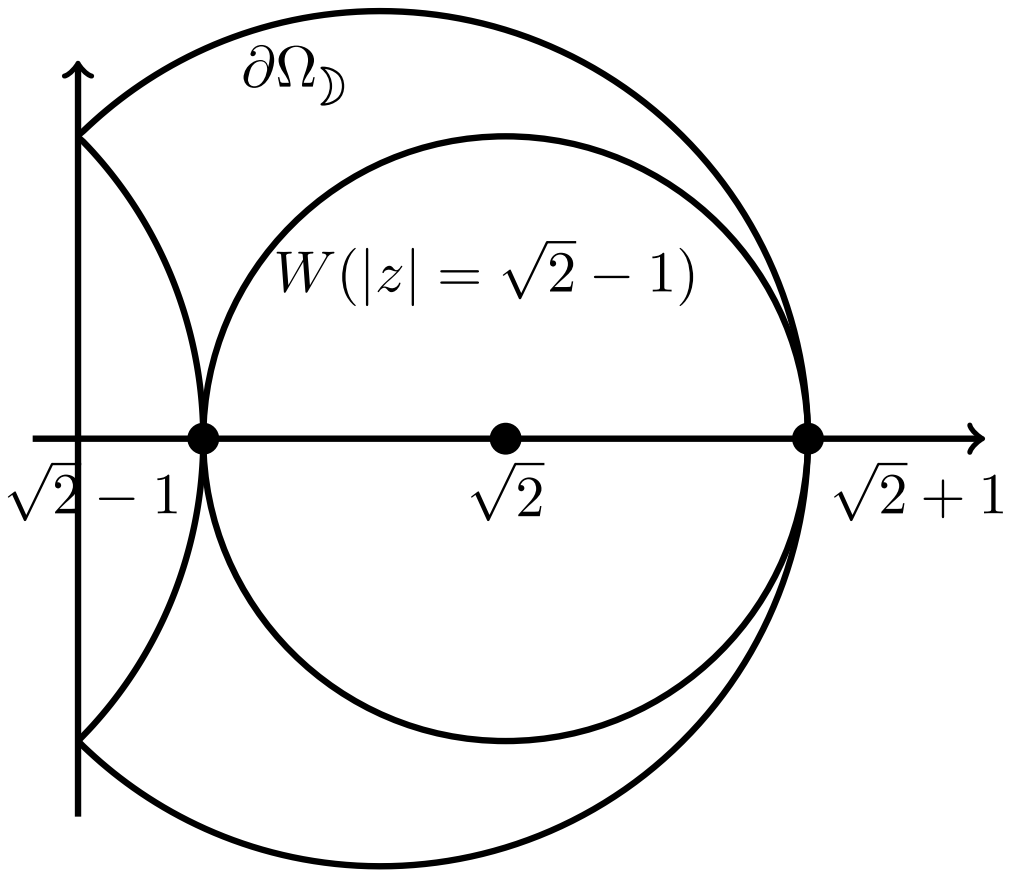
\begin{figure}[htbp]
	\centering
	
	\begin{tikzpicture}[scale=2.0]
		
		%
		%
		%
		
		\draw[->, very thick]
		(-0.15,0) -- (3,0)
		node[right] { };
		
		\draw[->, very thick]
		(0,-1.25) -- (0,1.25)
		node[above] { };
		
		
		\draw[
		very thick,
		domain=-90:90,
		samples=180,
		variable=\t
		]
		plot
		(
		{
			sqrt(
			2+cos(2*\t)
			-sqrt((2+cos(2*\t))^2-1)
			)*cos(\t)
		},
		{
			sqrt(
			2+cos(2*\t)
			-sqrt((2+cos(2*\t))^2-1)
			)*sin(\t)
		}
		);
		
		
		\draw[
		very thick,
		domain=-90:90,
		samples=180,
		variable=\t
		]
		plot
		(
		{
			sqrt(
			2+cos(2*\t)
			+sqrt((2+cos(2*\t))^2-1)
			)*cos(\t)
		},
		{
			sqrt(
			2+cos(2*\t)
			+sqrt((2+cos(2*\t))^2-1)
			)*sin(\t)
		}
		);
		
		%
		%
		%
		%
		%
		%
		%
		%
		
		\draw[
		very thick
		]
		(1.4142135624,0) circle (1);
		
		
		\fill (1.4142135624,0) circle (1.5pt);
		
		
		\fill (0.4142135624,0) circle (1.5pt);
		\fill (2.4142135624,0) circle (1.5pt);
		
		
		\draw[
		densely dotted,
		thin
		]
		(0,0) -- (0.4142135624,0);
		
%
		
		\node[
		below,
		font=\small
		]
		at (1.4142135624,0)
		{$\displaystyle  \sqrt2 $ };
		
		
		\node[
		below left,
		font=\small
		]
		at (0.4142135624,0)
		{$\sqrt2-1$};
		
		\node[
		below right,
		font=\small
		]
		at (2.4142135624,0)
		{$\sqrt2+1$};
		
		
%
		
		\node[
		font=\small
		]
		at (0.72,1.2)
		{$\partial\Omega_{\!\!\rightmoon}$};
		
		\node[
		font=\small
		]
		at (1.35,0.55)
		{$W(|z|=\sqrt2-1)$};

	\end{tikzpicture}
	
	\caption{The right half of the lune
		$\Omega_{\!\!\rightmoon}=\{w:|w^2-1|<2|w|\}$
		and the extremal disk corresponding to
		$W(z)=(1+z)/(1-z)$ at the sharp radius
		$\mathcal{R}_{\mathcal{CV}_{\!\!\!\rightmoon}}=\sqrt2-1$.}
	\label{fig:lune-extremal}
	
\end{figure}
To establish the sharpness of the radius, consider the function \(f(z)=z/(1-z)\) for which \(W(z)=(1+z)/(1-z).\) 
Let \(z=\mathcal{R}_{\mathcal{CV}_{\!\!\!\rightmoon}}=\sqrt2-1.\) Then
\[
W(\mathcal{R}_{\mathcal{CV}_{\!\!\!\rightmoon}})=\frac{1+\mathcal{R}_{\mathcal{CV}_{\!\!\!\rightmoon}}}{1-\mathcal{R}_{\mathcal{CV}_{\!\!\!\rightmoon}}}=\frac{1}{\sqrt2-1}.
\]
Consequently, we obtain
\[
|W(\mathcal{R}_{\mathcal{CV}_{\!\!\!\rightmoon}})^2-1|=\left|\frac{1-(\sqrt2 -1)^2}{(\sqrt2 -1)^2}\right|=\left|\frac{2}{\sqrt{2}-1}\right|=2|W(\mathcal{R}_{\mathcal{CV}_{\!\!\!\rightmoon}})|.
\]
Thus we have \(|W(\mathcal{R}_{\mathcal{CV}_{\!\!\!\rightmoon}})^2-1|=2|W(\mathcal{R}_{\mathcal{CV}_{\!\!\!\rightmoon}})|,\) which shows that  \(W(\mathcal{R}_{\mathcal{CV}_{\!\!\!\rightmoon}})\) lies precisely on the boundary of the lune region \(\Omega_{\!\!\rightmoon}\).  Therefore, no radius larger than \(\sqrt2-1\) can satisfy the defining condition. Hence the radius is sharp, and \(\mathcal{R}_{\mathcal{CV}_{\!\!\!\rightmoon}}(\mathcal{ST}(1/2))=\sqrt2-1.\)
\end{proof}
	
The preceding results were obtained by considering specific geometric
regions associated with different Ma-Minda domains. We now apply the
same estimation technique to general regions. 
In the following theorem, we consider the
class $\mathcal{CV}_{1/2}$ of all functions $f\in \mathcal{A}$ satisfying $\left|zf''(z)/f'(z)\right|<1/2$.  The \(\mathcal{CV}_{1/2}\)-\emph{radius} for a class \(\mathcal{M}\) is defined by
\[
\mathcal{R}_{\mathcal{CV}_{1/2}}(\mathcal{M})=\sup\left\{r\in(0,1]:\left|\frac{zf''(z)}{f'(z)}\right|<\frac{1}{2}\text{ for all }|z|<r,\ f\in\mathcal{M}\right\}.
\]	
\begin{theorem}
		The $\mathcal{CV}_{1/2}$-radius  of the class of starlike functions of order \(1/2\)   is \[\mathcal{R}_{\mathcal{CV}_{1/2}}(\mathcal{ST} (1/2))=1/5.\]
\end{theorem}
\begin{proof}
Let \(f \in \mathcal{ST}(1/2)\) and let \(\lvert z \rvert=r<1.\) Since \(w(z)=w\in \mathcal{B}_0,\) Schwarz's lemma gives \(\lvert w \rvert \le \lvert z \rvert.\) Thus, we have \(\lvert w\rvert =\rho \le r.\) Define
\[
W(z)=1+\frac{zf''(z)}{f'(z)}.
\]
We seek the largest \(r\) such that \(W(z)\) lies in the region \(\Omega=\{w \in \mathbb{C}: |w-1|<1/2\}\) for every \(\lvert z \rvert <r.\)  By  \eqref{p2ucveqn2} together with the inequality \(1-\rho \le |1-w| \le 1+\rho,\) we have
\[
\lvert W-1 \rvert -\frac12 \le   \frac{2\rho}{1-\rho}  + \frac{r^2 -\rho^2}{(1-r^2)(1-\rho)} -\frac12.
\]
On simplifying, we have
\begin{equation}
	\lvert W-1 \rvert -\frac12  \le  \frac{4\rho(1-r^2) +2(r^2-\rho^2)-(1-\rho)(1-r^2)}{2(1-\rho)(1-r^2)}. \label{p2requiredestimate}
\end{equation}
Since the denominator of the right hand side in \eqref{p2requiredestimate} is positive, it suffices to determine the sign of its numerator.  Let us define the numerator as a function of \(\rho\) given by
\[
F(\rho):=-2\rho^2+\rho(5-5r^2)+3r^2-1, \qquad 0\leq\rho\leq r.
\]
Since \(F\) is a quadratic in \(\rho\), its maximum on \([0,r]\) is attained either at one of the endpoints or at its vertex \(\rho=5(1-r^2)/4\). Thus, \(\max_\rho(F)=\max \{F(0), F(r), F(5(1-r^2)/4)\},\) whenever the vertex belong to the interval \([0,r].\) At the first end point, \(F(0)=3r^2-1<0\) whenever \(r<\sqrt{1/3}\).  Since \(\mathcal{R}_{\mathcal{CV}_{1/2}}<\sqrt{1/3}, \text{ we have } F(0)<0 \text{ whenever } \rho \in [0,\mathcal{R}_{\mathcal{CV}_{1/2}}].\) At the other end point,  \(F(r)=-5r^3+r^2+5r-1=(1-r^2)(5r-1)<0\) if and only if \(r<1/5.\) On examining the vertex, the condition that the vertex belong to \( [0,\mathcal{R}_{\mathcal{CV}_{1/2}}]\) is \(5r^2+4r-5\ge 0\) or \(r\geq(\sqrt{29}-2)/5. \)  Since \(\mathcal{R}_{\mathcal{CV}_{1/2}}=1/5 < (\sqrt{29}-2)/5,\) the vertex lies outside the interval \([0,\mathcal{R}_{\mathcal{CV}_{1/2}}]\). Therefore, for
\(0\leq r\leq \mathcal{R}_{\mathcal{CV}_{1/2}}\), the maximum of \(F\) is attained at one of the
endpoints. Since both endpoint values are negative for \(r<1/5\), from \eqref{p2requiredestimate} it follows that \(|W(z)-1|<1/2,
\quad |z|<1/5.\)  Thus \(W(z)\in
\left\{w\in\mathbb{C}:|w-1|<1/2\right\}\) for every \(f\in\mathcal{ST}(1/2)\) and \(|z|<1/5.\) Hence, \(\mathcal{R}_{\mathcal{CV}_{1/2}}=1/5.\)
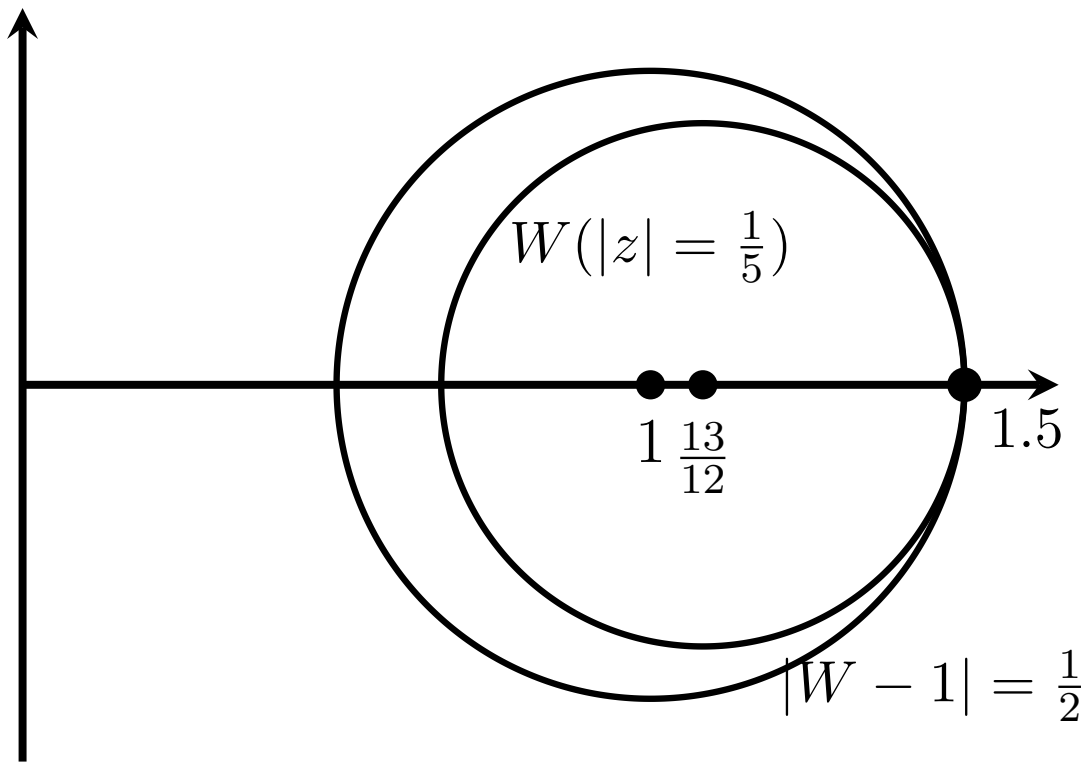
\begin{figure}[htbp]
	\centering
\begin{tikzpicture}
	\begin{axis}[
		axis lines=middle,
		axis equal image,
		xmin=0, xmax=1.65,
		ymin=-0.6, ymax=0.6,
		xlabel={ },
		ylabel={ },
		xtick={1},
		ytick={0},
		samples=400,
		clip=false,
		line width=1.5pt,
		every axis plot/.append style={line width=1.5pt}
		]
		
		%
		
		\addplot[
		black,
		very thick,
		domain=0:2*pi,
		samples=400,
		parametric
		]
		(
		{(13/12)+(5/12)*cos(deg(x))},
		{(5/12)*sin(deg(x))}
		);
		
		
		\addplot[
		black,
		very thick,
		domain=0:2*pi,
		samples=400,
		parametric
		]
		(
		{1+(1/2)*cos(deg(x))},
		{(1/2)*sin(deg(x))}
		);
		
		
		\addplot[
		only marks,
		mark=*,
		mark size=2pt,
		black
		]
		coordinates {(1,0)};
		
%
		
		\addplot[
		only marks,
		mark=*,
		mark size=2.5pt,
		black
		]
		coordinates {(1.5,0)};
		
		\node[
		below right,
		font=\small
		]
		at (axis cs:1.5,0)
		{$1.5$};
		
		
		\addplot[
		only marks,
		mark=*,
		mark size=2pt,
		black
		]
		coordinates {(13/12,0)};
		
		\node[
		below,
		font=\small
		]
		at (axis cs:1.0833,-0.02)
		{$\frac{13}{12}$};
		
		
		\node[
		black,
		font=\small
		]
		at (axis cs:1,0.22)
		{$W(|z|=\frac15)$};
		
		\node[
		black,
		font=\small
		]
		at (axis cs:1.45,-0.48)
		{$|W-1|=\frac12$};
		
	\end{axis}
\end{tikzpicture}
	\caption{The region \(\left\{w\in\mathbb{C}:|w-1|<1/2\right\}\) and the extremal disk corresponding to
	$W(z)=(1+z)/(1-z)$ at the sharp radius
	$r=1/5$.}
\label{fig:diskatone}

\end{figure}
To establish sharpness, consider the function \(f(z)=z/(1-z) \text{ for which } W(z)=(1+z)/(1-z).\)  At \(|z|=\mathcal{R}_{\mathcal{CV}_{1/2}}=1/5\) for the choice \(z=1/5,\) we have \(|W(1/5)-1|=|3/2 -1|=1/2. \)  Thus for \(|z|=1/5\) we have \(W(z)\) lies on the boundary of the disk \(\left\{w\in\mathbb{C}:|w-1|<1/2\right\}.\) Therefore, no radius larger than \(1/5\) is possible, and hence the
estimate is sharp.
\end{proof}
In the following theorem, we consider the
class $\mathcal{CV}(1/2)$ of all functions $f\in \mathcal{A}$ satisfying $\operatorname{Re}(1+zf''(z)/f'(z))>1/2$.   We determine the radius of convexity of order half for the class \(\mathcal{ST}(1/2).\)  The \(\mathcal{CV}(1/2)\)-\emph{radius} for a class \(\mathcal{M}\) is defined by
\[
\mathcal{R}_{\mathcal{CV}(1/2)}(\mathcal{M})=\sup\left\{r\in(0,1]:\operatorname{Re}\left(1+\frac{zf''(z)}{f'(z)}\right)>\frac{1}{2}\text{ for all }|z|<r,\ f\in\mathcal{M}\right\}.
\]	
\begin{theorem}
	The radius of convexity of order \(1/2\) for the class of starlike functions of order \(1/2\)  is   \(\mathcal{R}_{\mathcal{CV}(1/2)}(\mathcal{ST}(1/2))=1/3.\)
\end{theorem}
\begin{proof}
Let \(f \in \mathcal{ST}(1/2)\) and let \(\lvert z \rvert=r<1.\) Since \(w(z)=w\in \mathcal{B}_0,\) Schwarz's lemma gives \(\lvert w \rvert \le \lvert z \rvert.\) Thus, we have \(\lvert w\rvert =\rho \le r.\) Define
\[
W(z)=1+\frac{zf''(z)}{f'(z)}.
\]
We seek the largest \(r\) such that \(W(z)\) belongs to the region \(\Omega=\{w \in \mathbb{C}: \operatorname{Re}(w)>1/2\}\) for every \(\lvert z \rvert <r.\) Using \eqref{p2realconvex} together with \(1-\rho \le |1-w| \le 1+\rho\), we have
\begin{equation*}
	\operatorname{Re}\left(1+\frac{zf''(z)}{f'(z)}\right)\ge  \frac{1-\rho^2}{(1+\rho)^2} - \frac{r^2 -\rho^2}{(1-r^2)(1-\rho)}.
\end{equation*}
On Subtracting \(1/2\) on both side and simplifying, we have
\[
\operatorname{Re}\left(1+\frac{zf''(z)}{f'(z)}\right)-\frac12\ge	\frac{2(1-\rho)^2(1-r^2)-2(r^2-\rho^2)(1+\rho)-(1-r^2)(1-\rho^2)}{2(1-r^2)(1-\rho^2) }.
\]
The denominator of the right-hand side is positive for \(0<r<1\) and \(0\leq\rho\leq r\).  On simplifying the numerator and considering it as a function of \(\rho,\) we define
\[
F(\rho):=1 - 3 r^2 - (4 - 2 r^2) \rho + (5   - 3 r^2) \rho^2 + 2 \rho^3.
\]
Since \(\rho\in[0,r]\), the minimum of \(F\) on this interval is attained either at an endpoint or at a critical point lying in the interval.  The critical points of \(F\) are obtained from \( F'(\rho)=0, \) which gives \(\rho=1/3,\text{ and } \rho=r^2-2. \) However, for \(0<r<1\), we have \( r^2-2<-1. \) So this critical point does not belong to the interval \([0,r]\). Therefore \(\min_\rho F=\min\{F(0),F(r),F( 1/3)\}.\) We first examine the endpoint values. \(F(0)=1-3r^2>0\) whenever \(r<1/\sqrt{3}.\) Since \(\mathcal{R}_{\mathcal{CV}(1/2)}=1/3<1/\sqrt{3},\) we obtain \(F(0)>0 \text{ in } [0,\mathcal{R}_{\mathcal{CV}(1/2)}].\) At the other end point,  \(F(r)=-(-1 + r)^2 (1 + r) (-1 + 3 r)>0\) for \(r<1/3=\mathcal{R}_{\mathcal{CV}(1/2)}.\)  When \(\rho=1/3, \text{ we have } F(1/3)=8(1-9r^2)/27>0\) only if \(r<1/3.\)   Consequently, \(F(\rho)>0 \quad \text{for }0\le\rho\le r<1/3. \)  It follows that  \(\operatorname{Re}(W(z))>1/2,\) in \(|z|<r\) for every \(r\le \mathcal{R}_{\mathcal{CV}(1/2)}.\)
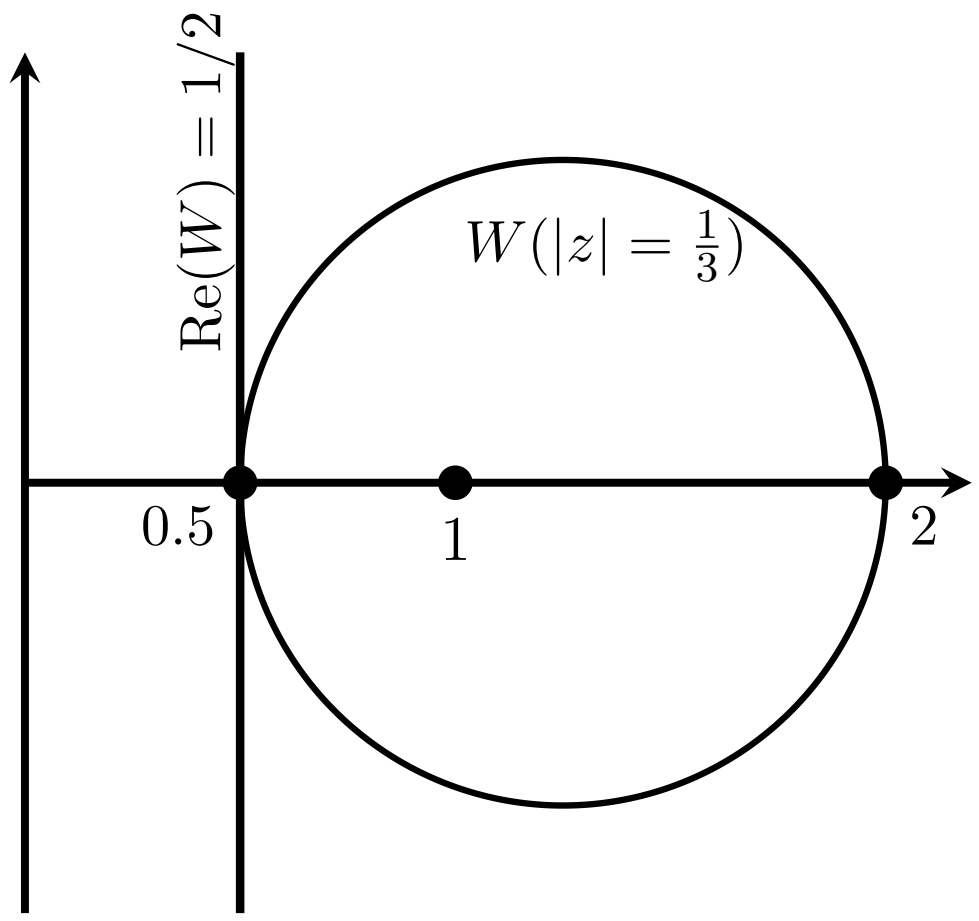
\begin{figure}[htbp]
	\centering
	\begin{tikzpicture}
		\begin{axis}[
			axis lines=middle,
			axis equal image,
			xmin=0, xmax=2.2,
			ymin=-1, ymax=1,
			xlabel={ },
			ylabel={ },
			xtick={1},
			ytick={0},
			samples=400,
			clip=false,
			line width=1.5pt,
			every axis plot/.append style={line width=1.5pt}
			]
			
			%
			%
			
			\addplot[
			black,
			very thick,
			domain=0:2*pi,
			samples=400,
			parametric
			]
			(
			{5/4 + (3/4)*cos(deg(x))},
			{(3/4)*sin(deg(x))}
			);
			
			\addplot[
			black,
			ultra thick
			]
			coordinates {
				(1/2,-1)
				(1/2,1)
			};
			
			\addplot[
			only marks,
			mark=*,
			mark size=2.5pt,
			black
			]
			coordinates {(1,0)};
			
%
			\addplot[
			only marks,
			mark=*,
			mark size=2.5pt,
			black
			]
			coordinates {(1/2,0)};
			
			\node[
			left,
			font=\small
			]
			at (axis cs:0.5,-0.1)
			{$0.5$};
			
			\addplot[
			only marks,
			mark=*,
			mark size=2.5pt,
			black
			]
			coordinates {(2,0)};
			
			\node[
			left,
			font=\small
			]
			at (axis cs:2.18,-0.1)
			{$2$};
			\node[
			font=\small
			]
			at (axis cs:1.35,0.55)
			{$W(|z|=\frac13)$};
			
			\node[
			font=\small,
			rotate=90
			]
			at (axis cs:0.42,0.7)
			{$\operatorname{Re}(W)=1/2$};
		\end{axis}
	\end{tikzpicture}
	\caption{The region \(\left\{w\in\mathbb{C}:\operatorname{Re}(w)>1/2\right\}\) and the extremal disk corresponding to $W(z)=(1+z)/(1-z)$ at the sharp radius $\mathcal{R}_{\mathcal{CV}(1/2)}=1/3$.}
	\label{fig:sharpness-convexity}
\end{figure}
To establish sharpness, consider the function \(f(z)=z/(1-z),\) for which \(W(z)=(1+z)/(1-z).\) At \(|z|=\mathcal{R}_{\mathcal{CV}(1/2)},\) for the choice \(z=-1/3,\) we have \(\operatorname{Re}(W(-1/3))=1/2.\)  Therefore, the condition \(\operatorname{Re}W>1/2\) fails at \(r=1/3\), showing that the radius cannot be increased.
\end{proof}

A function $f\in \mathcal{A}$ is called reciprocal convex of order 1/2 if $\operatorname{Re} (f'(z)/(zf'(z))')>1/2$ and the class of all such functions is denoted by $\mathcal{RCV}_{1/2}$. The \(\mathcal{RCV}_{1/2}\)-\emph{radius} for a class \(\mathcal{M}\) is defined by
\[
\mathcal{R}_{\mathcal{RCV}_{1/2}}(\mathcal{M})=\sup\left\{r\in(0,1]:\operatorname{Re}\left(\frac{f'(z)}{(zf'(z))'}\right)>\frac{1}{2}\text{ for all }|z|<r,\ f\in\mathcal{M}\right\}.
\]	

\begin{theorem}
The radius of reciprocal convexity of order \(1/2\) for the class of starlike functions of order \(1/2\) is  \[ \mathcal{R}_{\mathcal{RCV}_{1/2}}(\mathcal{ST}(1/2))=1/3.\]
\end{theorem}
\begin{proof}
Let \(f \in \mathcal{ST}(1/2)\) and let \(\lvert z \rvert=r<1.\) Since \(w(z)=w\in \mathcal{B}_0,\) Schwarz's lemma gives \(\lvert w \rvert \le \lvert z \rvert.\) Thus, we have \(\lvert w\rvert =\rho \le r.\) Define
\[
W(z)=1+\frac{zf''(z)}{f'(z)}.
\]
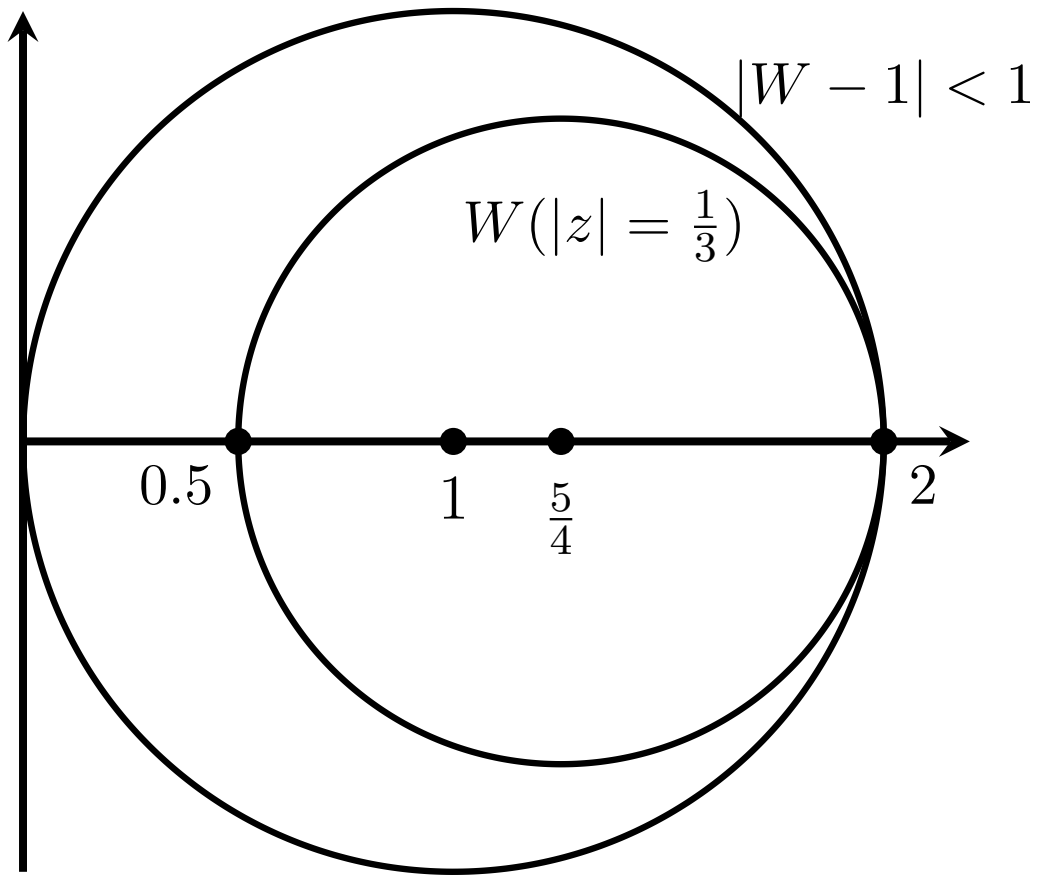
\begin{figure}[htbp]
	\centering
	\begin{tikzpicture}
		\begin{axis}[
			axis lines=middle,
			axis equal image,
			xmin=0, xmax=2.2,
			ymin=-1, ymax=1,
			xlabel={ },
			ylabel={ },
			xtick={1},
			ytick={0},
			samples=400,
			clip=false,
			line width=1.5pt,
			every axis plot/.append style={line width=1.5pt}
			]
			
			%
			%
			%
			
			\addplot[
			black,
			very thick,
			domain=0:2*pi,
			samples=500,
			parametric
			]
			(
			{5/4 + (3/4)*cos(deg(x))},
			{(3/4)*sin(deg(x))}
			);
			
			%
			%
			
			\addplot[
			black,
			very thick,
			domain=0:2*pi,
			samples=500,
			parametric
			]
			(
			{1 + cos(deg(x))},
			{sin(deg(x))}
			);
			
			
			\addplot[
			only marks,
			mark=*,
			mark size=1.8pt,
			black
			]
			coordinates {(1,0)};
			
%
			%
			%
			%
			
			\addplot[
			only marks,
			mark=*,
			mark size=1.8pt,
			black
			]
			coordinates {(1/2,0)};
			
			\node[
			below left,
			font=\small
			]
			at (axis cs:0.5,0)
			{$0.5$};

			\addplot[
			only marks,
			mark=*,
			mark size=1.8pt,
			black
			]
			coordinates {(2,0)};
			
			\node[
			below right,
			font=\small
			]
			at (axis cs:2,0)
			{$2$};
			
			\addplot[
			only marks,
			mark=*,
			mark size=1.8pt,
			black
			]
			coordinates {(5/4,0)};
			
			\node[
			below,
			font=\small
			]
			at (axis cs:1.25,-0.04)
			{$\frac54$};
			
			
%
%
			
%
			
			\node[
			font=\small
			]
			at (axis cs:1.35,0.5)
			{$W(|z|=\frac13)$};
			
			\node[
			font=\small
			]
			at (axis cs:2,0.82)
			{$|W-1|<1$};
			
		\end{axis}
	\end{tikzpicture}
	\caption{The region \(\left\{w\in\mathbb{C}:|W-1|<1\right\}\) and the extremal disk corresponding to
		$W(z)=(1+z)/(1-z)$ at the sharp radius
		$\mathcal{R}_{\mathcal{CV}}=1/5$.}
	\label{fig:sharpness-reciprocal}
\end{figure}
We seek the largest \(r\) such that \(W(z)\) belongs to the region \(\Omega=\{w \in \mathbb{C}: \operatorname{Re}(1/w)>1/2\}.\)  Using the result, \(\operatorname{Re}(z)> \alpha\) if and only if \(\left|(z-1)/(z+(1-2\alpha))\right|<1\) \cite[See p.32]{complexbook} and taking, \(\alpha=1/2\) and \(z=1/W,\) it is sufficient to prove \(|(1/W -1)/(1/W)|<1\), or equivalently, \(|W-1|<1.\) Using \eqref{p2ucveqn2} together with \(1-\rho \le |1-w| \le 1+\rho\), we have
\begin{equation*}
	\lvert W-1 \rvert \le \frac{2\rho}{1-\rho}+\frac{r^2 -\rho^2}{(1-r^2)(1-\rho)}.
\end{equation*}
On subtracting \(1\) both side and simplifying, we have
\[
|W-1|-1 \le \frac{-1 + 2 r^2 + 3 (1 -  r^2 )\rho - \rho^2}{(1-r^2)(1-\rho)}.
\]
Since \(0\leq\rho\leq r<1\), the denominator is positive. Hence, it remains to analyze the numerator. Define
\[
H(\rho):=-1 + 2 r^2 + 3 (1 -  r^2 )\rho - \rho^2,
\]
which is a parabola open downward for \(\rho \in [0,r]\) with vertex at \(3(1-r^2)/2.\) The maximum of \(H\) is attained at the end points of the interval \([0,r]\) or at the vertex.  The vertex lies inside \([0,r]\) if and only if \(3(1-r^2)/2 \le r\) which is equivalent to \(r\ge (\sqrt{10}-1)/3 \approx 0.720759.\) Since \(\mathcal{R}_{\mathcal{RCV}_{1/2}}=1/3 < 0.720759,\)  the vertex lies outside \([0,\mathcal{R}_{\mathcal{RCV}_{1/2}}].\)  Consequently, the maximum of \(H\) on \([0,r]\) is attained at one of the end points. At \(\rho=0,\) we have \(H(0)=-1+2r^2<0\) if \(r<1/ \sqrt{2}.\)  We can see that \(\mathcal{R}_{\mathcal{RCV}_{1/2}}=1/3<1/\sqrt{2},\) hence, \(H(0)<0\) in \([0,\mathcal{R}_{\mathcal{RCV}_{1/2}}].\)
At the other end point, \(H(r)=(r^2-1)(1-3r)<0\) if and only if  \(r<1/3=\mathcal{R}_{\mathcal{RCV}_{1/2}}.\) It follows that \(|W(z)-1|<1 \text{ in } |z|< \mathcal{R}_{\mathcal{RCV}_{1/2}}=1/3.\) Hence, \(\operatorname{Re}\left( 1/W(z)\right)>1/2,\) and consequently, the radius of reciprocal convexity of order half is \(\mathcal{R}_{\mathcal{RCV}_{1/2}}(\mathcal{ST}(1/2))=1/3.\) To estimate the sharpness, consider the function \(f(z)=z/(1-z)\) for which \(W(z)=(1+z)/(1-z).\)  For \(|z|=\mathcal{R}_{\mathcal{RCV}_{1/2}}\) and for the choice of \(z=1/3,\) we have \[\left| W(1/3)-1 \right|=\left|\frac{(2/3)}{1-(1/3)}\right|=1.\]  Thus the condition \(|W-1|<1\) fails at \(r=1/3\). Hence the radius cannot be increased, and therefore the estimate is sharp.
\end{proof}

	\bigskip
	\parskip6pt \parindent0in
	\textbf{Declarations}
	
	\textit{Acknowledgments.} The first author is supported by a junior research fellowship from UGC, New Delhi, India.
	
	\noindent\textit{Author Contributions.} Both authors contributed equally   and approved the final manuscript.
	
	\textit{Conflict of Interest.} No conflict of interest.
	
	\textit{Competing Interests.} The authors declare no competing interests.
	
	\textit{Data Availability.} No datasets were generated or analysed during the current study.

	\textit{Funding.} No funding.
	
	\textit{Code Availability.} Some   symbolic computations were carried out in \texttt{Mathematica} and code is available on request.
	
	\textit{Materials Availability.} No datasets were generated or analysed during the current study.
	
	\textit{Use of Large Language Models, AI and Machine Learning Tools.} None declared.
	
	\textit{Ethics Approval and Consent to Participate.} Not applicable.
	
	\textit{Consent for Publication.} Not applicable.

\bibliographystyle{plain}
\bibliography{references2}
	
	\end{document}